\documentclass[12pt, 14paper,reqno]{amsart}
\usepackage{amsmath,amsfonts,amssymb}
\usepackage{mathrsfs}
\usepackage{longtable}
\usepackage[breaklinks]{hyperref}
\usepackage{graphicx}

\theoremstyle{plain}
\newtheorem{thm}{Theorem}[section]
\newtheorem{lem}{Lemma}[section]

\newtheorem{rem}{Remark}[section]

\newtheorem{thma}{Theorem}

\theoremstyle{proof}

\numberwithin{equation}{section}

\begin{document} 
\title[Exponents of class groups of imaginary quadratic fields]{On the exponents of class groups of tuples of imaginary quadratic fields}
\author{Ankurjyoti Chutia and Azizul Hoque}
\address{Department of Mathematics, Gauhati University, Guwahati-781014, Assam, India.}
\email{ankurjyoti878@gmail.com}
\address{Department of Mathematics, Gauhati University, Guwahati-781014, Assam, India.}
\email{azizul@gauhati.ac.in; ahoque.ms@gmail.com}
\date{\today}
\maketitle


\begin{abstract}
Let $n\geq1$ and $k\geq3$ be odd integers.  Assume that $\ell$ is a prime number and $m\geq 0$ is an integer such that $\gcd\left(k,\ell\right)=1$  and $\ell^{2m}<4k^{n}$. We prove that the class group of $\mathbb{Q}(\sqrt{\ell^{2m}-4k^n})$ has a subgroup isomorphic to $\mathbb{Z}/n\mathbb{Z}$. This improves some earlier results. We then use this result to construct the following infinite family of certain tuples of  imaginary quadratic fields, 
$$\left(\mathbb{Q}(\sqrt{D}), \mathbb{Q}(\sqrt{D+1}), \mathbb{Q}(\sqrt{D+2^{2m}}), \mathbb{Q}(\sqrt{D+3^{2m}}), \mathbb{Q}(\sqrt{D+5^{2m}}), \ldots, \mathbb{Q}(\sqrt{D+\ell^{2m}})\right)$$ 
with $3\leq \ell< |D|^{1/2m}$, whose class groups have a subgroup isomorphic to $\mathbb{Z}/n\mathbb{Z}$ for a given odd integer $n\geq 3$. 
\end{abstract}

\section{Introduction}
The study of class groups of quadratic fields (in fact, any number fields) is one of the fundamental topics in number theory. One of the classical problems we study in this topic  is that `{\it for a given integer $n > 1$, find quadratic fields whose class groups  have a subgroup isomorphic to $\mathbb{Z}/n\mathbb{Z}$}'. In general, class number is not easy to be computed. Alternately, we focus on divisibility property of the class number. In other words, we try to figure out some factors of the class number. For a given integer $n>1$, the Cohen-Lenstra heuristic \cite{CL84} predicts that a positive proportion of imaginary quadratic fields have class number divisible by $n$. Proving this heuristic seems out of reach with the current state of knowledge. Instead, several families of infinitely many imaginary quadratic fields with class number divisible by $n$ are known. Most of such families are of the type $\mathbb{Q}(\sqrt{\ell^2-\lambda^2k^n})$, where $\ell$ and $k$ are positive integers with some restrictions, and $\lambda\in\{1, \sqrt{2}, 2\}$.  We refer (cf. \cite{AC55, CHKP18,  NA22} for $\lambda=1$;  \cite{CH20, CH23} for $\lambda=\sqrt{2}$ and \cite{GR78, HO21,  RM98, YA70} for  $\lambda=2$) for further information. Our focus in this article will be on the family, $$\mathbb{K}_{\ell, k}:=\mathbb{Q}(\sqrt{\ell^{2m}-4k^n})$$ with $\ell, m,k, n$ being positive integers.  Note that by  $h(d)$, we denote the class number of the quadratic field $\mathbb{Q}(\sqrt{d})$. We begin with the subfamily $\mathbb{K}_{1, k}:=\mathbb{Q}(\sqrt{1-4k^n})$ of $\mathbb{K}_{\ell, k}$. The results concerning the $n$-divisibility of the class number of the imaginary quadratic field $\mathbb{K}_{1, k}$ include the following:

\begin{itemize}
\item[$\square$] Gross and Rohrlich {\cite[Theorem 5.3]{GR78}}  proved that if $n\geq 3$ is an odd integer and  $k>1$ is a positive integer, then 
 the class number of the imaginary quadratic field $\mathbb{K}_{1,k}$  is divisible by $n$.
 
\item[$\square$] Le \cite{LE87} gave a general version of the above result of Gross and Rohrlich \cite{GR78}. The precise result is as follows. 
Let $n$ be a positive integer and  $k>1$ a positive integer. Assume that $1-4k^n=a^2d$, where $a$ is a positive integer and $d<-3$ is a square-free. Then, except for $(n, k, a,d)\ne (4,2,3,-7)$, the following holds:
\begin{itemize}
\item[(i)] if $n$ is even and there exist positive integers $a_1$ and $a_2$ such that $a=a_1a_2$ and  $a_1^2+a_2^2d=2$ or $-2$, then $n/2$ divides $h(d)$;
\item[(ii)] otherwise, $n$ divides $h(d)$.
\end{itemize}
\item[$\square$] Cohn \cite{CO02} proved that for any integer $n\geq 1$, the class number of the imaginary quadratic field $\mathbb{K}_{1, 2}$ is divisible by $n$. 

\item[$\square$] Later, Louboutin \cite{LO09} proved a stronger result than the above results. He proved that for any integer $n>1$ and an odd integer $k\geq 3$, if at least one of the prime divisors of $k$ is congruent to $3$ modulo $4$, then the class group of the imaginary quadratic field $\mathbb{K}_{1, k}$ has  an element of order $n$.

\item[$\square$] In construst to the result of Gross and Rohrlich {\cite[Theorem 5.3]{GR78}}, Ishii \cite{IS11} proved that for any even integer $n\geq 6$, and an integer $k > 1$, the class number $\mathbb{K}_{1, k}$ is divisible by $n$ except $(k, n)=(13, 8)$.

\item[$\square$] Ito \cite{IT15} refined the above results by combining the methods of Le \cite{LE87} and Louboutin \cite{LO09} with results on positive integer solutions of certain Diophantine equations. 
\end{itemize}
Ito \cite{IT15} also studied the $n$-divisibility of the class number of the imaginary quadratic field $\mathbb{K}_{3, k}:=\mathbb{Q}(\sqrt{3^{2m}-4k^n})$. She proved that the class number of $\mathbb{K}_{3,k}$ is divisible by $n$ if $n\not \equiv 2 \pmod4$, and, with certain conditions, if $n\equiv 2\pmod4$. In the same paper, she also proved that if the square-free part of $\ell^2-4k^n$ is less than $1-4k^{n/2}$, then the class number of the imaginary quadratic field $\mathbb{Q}(\sqrt{\ell^2-4k^n})$ is divisible by $n$, whenever $\ell\geq 1$ is an odd integer. Later, Hoque \cite{HO21} further investigated the $n$-divisibility of the class number of the imaginary quadratic field $\mathbb{Q}(\sqrt{\ell^2-4k^n})$ when $n$ and $\ell$ are odd integers, and $k$ is a prime. More precisely, he proved: 
\begin{thma}[{\cite[Theorems 1.1 and 1.2]{HO21}}]\label{thmHO}
Let $\ell\geq 1$ and $n\geq 3$ be odd integers, and $k$  a prime such that $\gcd(\ell,k)=1$ and $\ell^2<4k^n$.
Suppose that $-d$ is the square-free part of $\ell^2-4k^n$. For $\ell\ne 1$, assume that one of the following holds:
\begin{itemize}
\item[(i)] $\ell\not\equiv \pm b\pmod q$ for any divisor $b$ of $a$ other than $a$ and for any prime divisor $q$ of $n$, and $d\ne 3$,
\item[(ii)] $2^{q-1}a\not\equiv b^q\pmod d$ for any divisor $b$ of $a$ other than $a$ and for any prime divisor $q$ of $n$. 
\end{itemize}
Then except for $(a,k,n)\in\{(5,2,3), (5,2,9), (11,2,5), (13, 2, 7)\}$, the class group of $\mathbb{Q}(\sqrt{-d})$ has a subgroup isomorphic to $\mathbb{Z}/n\mathbb{Z}$. Indeed, there are infinitely many such fields in this family. 
\end{thma}

The author used a classical result of Bugeaud and Shorey \cite{BS01} on the number of solutions of the generalized Ramanujan-Nagell equation as the main ingredient in the proof of Theorem \ref{thmHO}. 
The aim of this paper is (i) to remove the primality condition on $k$ and (ii)  to remove the conditions (i)-(ii) used in Theorem \ref{thmHO}, and (iii) to construct an infinite family of certain tuples of imaginary quadratic fields whose class groups have a subgroup isomorphic to $\mathbb{Z}/n\mathbb{Z}$ for a given integer $n>1$. In other words,  we deeply investigate the $n$-divisibility of the class number of the imaginary quadratic field $\mathbb{K}_{\ell, k}=\mathbb{Q}(\sqrt{\ell^{2m}-4k^n})$. The primality condition on $k$ restricts us to produce tuples of imaginary quadratic fields with class numbers divisible by $n$. Further, the family considers here is thicker than that in Theorem \ref{thmHO}. The precise result is:

\begin{thm}\label{thm1}
Let $n\geq1$ and $k\geq3$ be odd integers.  Assume that $\ell$ is any odd prime number and $m\geq 0$ is an integer such that $\gcd\left(k,\ell\right)=1$  and $\ell^{2m}<4k^{n}$. If $-d$ is the square-free part of $\ell^{2m}-4k^{n}$ such that $-d<-3$ and $\gcd\left(n,\,
\ell-\left(\frac{-d}{\ell}\right)\right)=1$, then the class group of $\mathbb{Q}(\sqrt{-d})$ has a subgroup isomorphic to  $\mathbb{Z}/n\mathbb{Z}$.

 
\end{thm}
\begin{rem}\label{rm1} We note down the following straightforward remarks.
\begin{itemize}
\item[(i)] It follows from Theorem \ref{thm1} that  for any odd integer $k \geq 3$, the class number of $\mathbb{Q}(\sqrt{1-4k^n})$ is divisible by a given odd integer $n \geq 3$. Further, this family of fields has infinitely many members each with class number divisible by $n$. Thus this particular case gives a stronger result than that of Cohn \cite{CO02}, Le \cite{LE87} and Louboutin \cite{LO09}.   
\item[(ii)] It is not hard to prove that there are infinitely many fields in Theorem \ref{thm1} with class group having a subgroups isomorphic $\mathbb{Z}/n\mathbb{Z}$. The proof of this fact goes along the same lines of that of \cite[Theorem 1.2]{CHKP18}. 
\end{itemize}
\end{rem}

In contrast to the proof of Theorem \ref{thmHO}, the result of Bugeaud and Shorey \cite[Theorem 2]{BS01} is not applicable in our case since $k$ is no longer restricted to a prime. Our method uses primitive divisors of Lehmer sequences and basic theory of quadratic fields. Indeed, some remarkable results of Bilu, Hanrot and Voutier \cite{BHV01, VO95} on the existence of primitive divisors of Lehmer sequences serve in our purpose.

\section{Lehmer numbers and their primitive divisors}
 A pair of algebraic integers  $\alpha$ and $\beta$ is  \textit{Lehmer pair} if  $(\alpha + \beta)^2$ and $\alpha\beta$ are non-zero coprime rational integers and $\alpha/\beta$ is not a root of unity. For a Lehmer pair $(\alpha, \beta)$, one defines the corresponding sequence of \textit{Lehmer numbers} by 
$$\mathcal{L}_n(\alpha, \beta)=\begin{cases}
\dfrac{\alpha^n-\beta^n}{\alpha-\beta}, & \text{ if $n$ is odd,} \vspace{1mm}\\
\dfrac{\alpha^n-\beta^n}{\alpha^2-\beta^2}, & \text{ if $n$ is even}.
\end{cases}$$
It is well known that all Lehmer numbers are non-zero rational integers. A prime divisor $p$ of $\mathcal{L}_n(\alpha, \beta)$ is \textit{primitive} if $p$ does not divide $(\alpha^2-\beta^2)^2
\mathcal{L}_1(\alpha, \beta) \mathcal{L}_2(\alpha, \beta) \cdots \mathcal{L}_{n-1}(\alpha, \beta)$. 
The least positive integer $r$ satisfying $ p\mid L_r(\alpha,\beta)$ is called the \emph{rank of apparition} of $p$ in the Lehmer sequence given by $\mathcal{L}_n(\alpha,\beta)$.
We derive the following lemma from the classical law of apparition due to Lehmer \cite{Lehmer1930} (also see, \cite[Theorem 2.0]{Durst1959}), which characterizes the rank of apparition of an odd prime in a Lehmer sequence.

\begin{lem}\label{lem:apparition} Given a Lehmer pair $(\alpha,\beta)$ and an odd prime $p$, assume that 
	$$
	a=(\alpha+\beta)^2,~~c=\alpha\beta,~~
	b=a-4c=(\alpha-\beta)^2
	$$
such that $p\nmid 2ac$. If $r$ is the rank of apparition of $p$ in the Lehmer sequence associated with the pair $(\alpha,\beta)$, then
	$$
	r\mid p-
	\left(\frac{ab}{p}\right), \text{ equivalently},~ r\mid p-
		\left(\frac{(\alpha^2-\beta^2)^2}{p}\right),
	$$
where $\left(\frac{\cdot}{p}\right)$ denotes the Legendre symbol.
\end{lem}
%

Bilu, Hanrot and Voutier \cite[Theorem 1.4]{BHV01} proved a beautiful result concerning the primitive divisors of $\mathcal{L}_n(\alpha, \beta)$. 
 
\begin{thma}[{\cite[Theorem 1.4]{BHV01}}]\label{thmBHV}
For any integer $n>30$,  $\mathcal{L}_n (\alpha, \beta) $ has a primitive divisor.
\end{thma}
If $\mathcal{L}_n(\alpha, \beta)$ does not have a primitive divisor, then the Lehmer pair $(\alpha, \beta)$ is called \textit{$n$-defective}.  
The Lehmer pairs $(\alpha_1, \beta_1)$ and $(\alpha_2, \beta_2)$ are said to be  \textit{equivalent} if $\alpha_1/\alpha_2=\beta_1/\beta_2\in \{\pm 1, \pm\sqrt{-1} \}$. 
Given a Lehmer pair $(\alpha, \beta)$, assume that $a=(\alpha+\beta)^2$ and $b=(\alpha-\beta)^2$. Then $\alpha=(\sqrt{a}\pm\sqrt{b})/2$ and $\beta=(\sqrt{a}\mp\sqrt{b})/2$. The pair $(a, b)$ is known as the \textit{parameters} corresponding to the Lehmer pair $(\alpha, \beta)$. We now recall the following lemma  \cite[Table 2]{BHV01}, which was originally appeared in  \cite[Theorem 1]{VO95}.
\begin{lem}\label{lemVO}
Let $n$ be an odd integer such that $7\leq n\leq 29$. Then, up to equivalence, all $n$-defective Lehmer pairs $(\alpha, \beta)$ with parameters $(a, b)$ are:
\begin{itemize}
\item[(i)] $(a, b)=(1,-7), (1, -19), (3, -5), (5, -7), (13, -3), (14, -22)$ when $n=7$;
\item[(ii)] $(a,b) = (5,-3), (7,-1),(7,-5)$ when $n=9$;
\item[(iii)] $ (a, b)=(1,-7)$ when $n=13$;
\item[(iv)] $(a,b) = (7,-1),(10,-2)$ when $n=15$. 
\end{itemize}
\end{lem}
Let $F_k$ (resp. $L_k$) denote the $k$-th term in the Fibonacci (resp. Lucas) sequence defined by $F_0=0,   F_1= 1$,
and $F_{k+2}=F_k+F_{k+1}$ (resp. $L_0=2,  L_1=1$, and $L_{k+2}=L_k+L_{k+1}$), where $k\geq 0$ is an integer. 
We now recall the following lemma from \cite[Theorem 1.3; Table 4]{BHV01}. 
\begin{lem}\label{lemBH}
All $5$-defective Lehmer pairs $(\alpha, \beta)$, up to equivalence,  with parameters $(a,b)$ are given by:
$$ (a, b)=\begin{cases}
(F_{k-2\varepsilon}, F_{k-2\varepsilon}-4F_k)\text{ with } k\geq 3,\\
 (L_{k-2\varepsilon}, L_{k-2\varepsilon}-4L_k)\text{ with } k\ne 1;
 \end{cases}
 $$
where  
$k\geq 0$ is any integer and $\varepsilon=\pm 1$.
\end{lem}
The following lemma helps us to handle the $5$-defective Lehmer pairs in the proof of Theorem \ref{thm1}. 
\begin{lem}[{\cite[Lemma 2.1]{HO20}}] \label{lemHO} For an integer $k\geq 0$, let $F_k$ (resp. $L_k$) denote the $k$-th Fibonacci (resp. Lucas) number.
 Then for $\varepsilon=\pm 1$,
\begin{itemize}
\item[(i)] $4F_k-F_{k-2\varepsilon}=L_{k+\varepsilon}$,
\item[(ii)] $4L_k-L_{k-2\varepsilon}=5F_{k+\varepsilon}$.
\end{itemize}
\end{lem}

 \begin{thma}[{\cite[Theorems 1 and 2]{BMS2006}}]\label{thmPP}
 Let $F_n$ (resp. $L_n$) be the $n$-th term of the Fibonacci (resp. Lucas) sequence. 
Then the only perfect powers in these sequences are $F_0 = 0, F_1 = 1, F_2 = 1, F_6= 8$ and $ F_{12} = 144$ (resp.  $L_1 = 1 $ and  $L_3 = 4$).
 \end{thma}

\section{A technical lemma}
The following lemma is a version of \cite[Lemma 1]{BS01}, which was later generalized in \cite[Corollary 3.1]{YU05}. Both of these results modified and corrected a result of Le \cite{LE95}. This proof is much simpler and uses only some easy properties of quadratic fields, omitting the use of the theory of Gaussian quadratic forms occurring in Le’s proof.
 
\begin{lem}\label{lem}
Let $-d<-3$ be square-free and congruent to $1$ modulo $4$, and $k>1$ an integer satisfying $\gcd\left(k,2d \right)=1 $.  Assume that $x, y, z\in$ $\mathbb{N}$ such that $\gcd\left(x,y \right)=1 $ and \begin{equation}\label{eq0.1}
x^{2}+dy^{2}=4k^{z}.
\end{equation} Then there exists $x_{1}, y_{1}, z_{1}\in$ $\mathbb{N}$ satisfying  $\gcd\left( x_{1}, y_{1}\right)=1 $ and $\lambda_{1}$, $\lambda_{2}\in\left\lbrace 1,-1\right\rbrace$ such that $z_{1}\mid z$, $z/z_1=t$ and \begin{equation}\label{eq0.2}
\frac{x+y\sqrt{-d}}{2}=\lambda_{1}\left( \frac{x_{1}+\lambda_{2}y_{1}\sqrt{-d}}{2}\right)^{t}. 
\end{equation} 
Further, the class group of the field $\mathbb{K}=\mathbb{Q}\left(\sqrt{-d} \right)$ contains a cyclic subgroup of order $z_{1}$. In particular,  $z_{1}\mid h\left(-d \right).$  
\end{lem}
\begin{proof} Let $\mathcal{O}_\mathbb{K}$ be the ring of integers of the field $\mathbb{K}$. Then $\mathcal{O}_K=\mathbb{Z}\left[\frac{1+\sqrt{-d}}{2} \right]$ as $-d\equiv 1\pmod 4$. Denote by $N\left(\cdot \right)$ the norm of elements, or ideals of $\mathcal{O}_\mathbb{K}$.

Putting $\alpha=\frac{x+y\sqrt{-d}}{2}$ and using the equality \eqref{eq0.1}, we get
 \begin{center}
$N\left(\alpha \right)=\alpha\bar{\alpha}= \left(\frac{x+y\sqrt{-d}}{2}\right)\left( \frac{x-y\sqrt{-d}}{2}\right) = \frac{ x^{2}+dy^{2}}{4}=k^{z} $. 
\end{center} 
It is easy to verify that the ideals $\alpha\mathcal{O}_\mathbb{K}$ and $\bar{\alpha}\mathcal{O}_\mathbb{K}$ are coprime. This implies that each of them is a $z$-th power. Particularly, we have \begin{center}
$\alpha\mathcal{O}_\mathbb{K}=\mathcal{I}^{z}$
\end{center}for some ideal $\mathcal{I}\subset\mathcal{O}_\mathbb{K}$. Further, the equality 
\begin{center}
$N\left( \mathcal{I}^{z}\right) =N\left( \alpha \right) =k^{z}$
\end{center} 
implies that 
\begin{equation}\label{eq0.3}
N\left( \mathcal{I}\right)=k.
\end{equation}

We now assume that $z_{1}$ is the smallest positive integer such that the ideal $\mathcal{I}^{z_{1}}$ is principal, say $\mathcal{I}^{z_{1}}=\beta \mathcal{O}_\mathbb{K}$. This shows that the ideal class containing $\mathcal{I}$ is of order $z_{1}$, and thus the class group contains a cyclic subgroup of order $z_{1}$.

We now write $\beta =\frac{x_1+y_1\sqrt{-d}}{2}$ with $x_1,y_1\in \mathbb{Z}$. Then using \eqref{eq0.3}, we get 
$$\frac{x_1^{2}+y_1^{2}d}{4}=N\left(\beta \right)=N\left( \mathcal{I}^{z_1}\right)=k^{z_{1}}.$$
The above equality gives $x_1^{2}+y_1^{2}d=4k^{z_{1}}$ and in view of $\alpha \mathcal{O}_\mathbb{K}=\mathcal{I}^{z}$, $\beta \mathcal{O}_\mathbb{K}=\mathcal{I}^{z_{1}}$, we have $z_1\mid z$  and, \begin{center}
$\alpha \mathcal{O}_\mathbb{K}=\beta^{\frac{z}{z_1}}\mathcal{O}_\mathbb{K}$.
\end{center} 
This gives \eqref{eq0.2} after properly choosing the signs $\lambda_{1}$ and $\lambda_{2}$.
\end{proof}

\section{Proof of Theorem \ref{thm1}} 
 
Let $-d$ be the square-free part of $\ell^{2m}-4k^{n}$. Then we can write 
 \begin{equation}\label{eq1.1}
 \ell^{2m}-4k^{n}=-da^{2}
 \end{equation} for some positive integer $a$. This shows that $\left( x,y,z\right) =\left( \ell^{m},a,n\right)$ is a positive integer solution of \eqref{eq0.1} and thus by Lemma \ref{lem}, we can write
\begin{equation}\label{eq1.2}
\frac{\ell^{m}+a\sqrt{-d}}{2}=\lambda_{1}\left( \frac{u+\lambda_{2}v\sqrt{-d}}{2}\right)^{t},\quad \lambda_{1},\lambda_{2}\in \left\lbrace  1,-1\right\rbrace ,
\end{equation} with \begin{equation}\label{eq1.3}
 n=n_{1}t,\quad \left( n_{1},t\in \mathbb{N} \right),
\end{equation}
where $u$ and $v$ are positive integers satisfying
 \begin{equation}\label{eq1.4}
u^{2}+dv^{2}=4k^{n_{1}},\quad \gcd\left(u, v\right)=1,
\end{equation}
and 
the class group of the field $\mathbb{K}=\mathbb{Q}(\sqrt{-d})$ contains a cyclic subgroup of order $n_1$.

We now define two integers in $\mathcal{O}_K$ with the help of \eqref{eq1.4} by
$$
   \alpha=\frac{u+\lambda_{2}v\sqrt{-d}}{2}, 
    \text{ and }
    \beta=\frac{-u+\lambda_{2}v\sqrt{-d}}{2}.$$
It is not difficult to verify that both $\alpha$ and $\beta$ are algebraic integers. Utilizing \eqref{eq1.4}, we get $\left( \alpha+\beta\right) ^{2}=-dv^{2}$ and $\alpha\beta=-k^{n_{1}}$. Thus $\left( \alpha+\beta\right) ^{2}$ and  $\alpha\beta$ are coprime, since $k$ is odd and $\gcd\left( k,vd\right)=1$. Furthermore, the following equality
$$ \frac{dv^{2}}{k^{n_{1}}}=\frac{\left( \alpha+\beta\right) ^{2}}{\alpha\beta}=\frac{\alpha}{\beta}+\frac{\beta}{\alpha}+2,$$
 gives
$$k^{n_{1}}\left( \frac{\alpha}{\beta}\right)^{2}+\left( 2k^{n_{1}}-dv^{2}\right)\frac{\alpha}{\beta}+k^{n_{1}}=0.$$   
Since $\gcd\left( k,vd\right)=1$ and hence $\gcd\left(k^{n_{1}}, 2k^{n_{1}}-dv^{2}\right)=1$, so that $\frac{\alpha}{\beta}$ is not an algebraic integer, and thus it is not a root of unity. Therefore, $\left( \alpha,\beta \right)$ is a Lehmer pair with parameters $\left( -dv^{2},u^{2}\right)$. Since $t$ is odd, the corresponding Lehmer sequence is given by 
$$\mathcal{L}_{t}\left(\alpha,\beta\right)=\frac{\alpha^{t}-\beta^{t}}{\alpha-\beta}.$$
We now apply  \eqref{eq1.2} to get 
\begin{equation}\label{eq1.6}
\left| \mathcal{L}_{t}\left(\alpha,\beta\right)\right|=\frac{\ell^{m}}{u}. 
\end{equation} 
The rest of the proof is divided into two parts based on the values of $m$.

\subsection*{Case I} In this case, we consider $m=0$. Since  $\mathcal{L}_{t}\left(\alpha,\beta\right)$ is a rational integer, by utilizing  \eqref{eq1.6} we get $u=1$, and hence $\left| \mathcal{L}_{t}\left(\alpha,\beta\right)\right|=1$.  In other words, the Lehmer number $\mathcal{L}_{t}\left(\alpha,\beta\right)$  has no primitive divisor. Employing Theorem \ref{thmBHV}, we get $t<30$. 

Further by Lemma \ref{lemVO}, the possiblities of Lehmer parameters up to equivalence can be $(-7,1)$ for both $t=9$ and $t=15$ and $(-19,1)$ when $t=7$. Since $\left(-dv^{2},u^{2}\right)=\left(-dv^{2},1\right)$ are the parameters of corresponding Lehmer pair $(\alpha,\beta)$, we have $dv^{2}=7$ and $dv^{2}=19$. Now using \ref{eq1.4}, we arrive at the following: \begin{equation}\label{eqx}
   2=k^{n_{1}}
\end{equation}
and 
\begin{equation}\label{eqxx}
	5=k^{n_{1}}.
\end{equation}
 Since $k$ is odd, \eqref{eqx} is not possible. Further \eqref{eq1.3} and \eqref{eqxx} together give us  $(d, v, u, k, n)=(19, 1, 1, 5, 7)$. Putting these values in  \eqref{eq1.1}, we get $$\ell^{2m}+19a^2=4\times 5^7.$$ By \texttt{Magma}\cite{BCP1997}, we obtain $(\ell, m, a)=(5, 3,\pm125)$, which contradicts the assumption $\gcd (k,\ell)=1$. This implies that $t\leq 5$.

We use  Lemma \ref{lemBH} for $t=5$, which gives $F_{k'-2\varepsilon}-4F_{k'}=1$ and $L_{k'-2\varepsilon}-4L_{k'}=1$, where $k'\geq 0$ is an integer and $\varepsilon\in\{-1, 1\}$. By Lemma \ref{lemHO}, one can verify that none of these are possible.

 We equate the real parts in \eqref{eq1.2} for $t=3$ to get $1-3v^{2}d=\pm4$. This implies that $3dv^{2}=5$, which is not possible. Thus $t=1$, and hence by \eqref{eq1.3}, we can conclude that the class group of the field $\mathbb{K}=\mathbb{Q}(\sqrt{-d})$ contains a cyclic subgroup of order $n$. 
 
 
\subsection*{Case II} In this case, we consider $m\geq1$. Employing \eqref{eq1.6}, we have $u=\ell^{m_{1}}$ for some integer $0\leq m_{1}\leq m$. Therefore $\left(\alpha^{2}-\beta^{2}\right)^{2}=-\ell^{2m_{1}}v^{2}d$, and hence \eqref{eq1.6} ensures that $\mathcal{L}_{t}\left(\alpha,\beta\right)$ has no primitive divisor for $m_{1}\geq 1$. As $\left(-dv^{2},u^{2}\right)=\left(-dv^{2},\ell^{2m_{1}}\right)$ is the corresponding parameters, so that Theorem \ref{thmBHV} and Lemma \ref{lemVO} together imply that $t\leq 5$. 

When $t=5$, we use Lemmas \ref{lemBH} and \ref{lemHO} to arrive at the following:
\begin{equation}\label{eqax}
L_{k'+\varepsilon}=-\ell^{2m_{1}}
\end{equation}
and 
\begin{equation}\label{eqaxx}
5F_{k'+\varepsilon}=-\ell^{2m_{1}}
\end{equation}
or, 
\begin{equation}\label{eqaxxx}
F_{k'-2\varepsilon}=\ell^{2m_{1}}
\end{equation}
and 
\begin{equation}\label{eqaxxxx}
L_{k'-2\varepsilon}=\ell^{2m_{1}}
\end{equation}

Clearly, \eqref{eqax} and \eqref{eqaxx} are not possible.  Further utilizing Theorem \ref{thmPP} in \eqref{eqaxxx}, we get 
$$(k'-2\varepsilon, \ell, 2m_1)=(0, 0, 2m_1), (1, 1, 2m_1), (2, 1, 2m_1), (6, 2, 3), (12, 12, 2),$$
which are not possible, since $\ell$ is prime.  

Upon utilizing Theorem \ref{thmPP} in \eqref{eqaxxxx}, we get $(k'-2\varepsilon, \ell, m_1)=(3, 2, 1)$. Since $u=\ell^{m_1}=2$, $v$ must be odd, and hence \eqref{eq1.4} becomes 
$$4+dv^2=4k^{n_1}. $$
This is not possible since $d$ is also odd.  Therefore, we arrive at $t\in\{1,3\}$. 

If $3\nmid n$, then $t=1$, and thus by \eqref{eq1.3}, we can conclude that the class group of the field $\mathbb{K}=\mathbb{Q}(\sqrt{-d})$ contains a cyclic subgroup of order $n$. 

  Otherwise, since $u=\ell^{m_{1}}$, so that equating the real parts in \ref{eq1.2} for $t=3$, we get 
$$
\ell^{2m_{1}}-3dv^{2}=\pm4\ell^{m-m_{1}}.
$$
Reading it modulo $\ell$ ( resp. $4$) when $\ell\neq 3$  ( resp. $\ell=3$), we get $m=m_{1}$ and thus above equation becomes 
\begin{equation}\label{an1}
\ell^{2m}-3dv^{2}=\pm4.
\end{equation} 
Reducing the above equation modulo $3$ for $\ell=3$, we get $\pm 1\equiv 0\pmod 3$. Which is not possible. Therefore $t=1$, and thus  we can conclude that the class group of the field $\mathbb{K}=\mathbb{Q}(\sqrt{-d})$ contains a cyclic subgroup of order $n$. 
 
Now for $\ell>3$, as $u=\ell^{m}$, so that \eqref{eq1.4} becomes 
\begin{equation}\label{an2}
 \ell^{2m}-4k^{\frac{n}{3}}=-dv^{2}.
\end{equation}
We now add \eqref{an1} with $3$ times of \eqref{an2} to get:
$$\ell^{2m}-3k^{\frac{n}{3}}=\pm 1.$$
As $\ell>3$ is prime, reading the above equation modulo $4$, we get either $k^{\frac{n}{3}}\equiv 0\pmod 4$ or $k^{\frac{n}{3}}\equiv 2\pmod 4$. These none of these are possible, since $k$ is odd.  This confirms that $t=1$, and hence by \eqref{eq1.3} we conclude that the class group of the field $\mathbb{K}=\mathbb{Q}(\sqrt{-d})$ contains a cyclic subgroup of order $n$. 
%

We now consider the final case,  that is, $m_{1}=0$. In this case, $u=1$ and thus \eqref{eq1.4} gives
 $$1-4k^{\frac{n}{t}}=-dv^{2}.$$
 Since $\mathcal{L}_t(\alpha, \beta)=\pm \ell^{m}$, so that $\ell$ is the only possible primitive divisor of  the Lehmer number $\mathcal{L}_t(\alpha, \beta)$. We first assume that $\ell$ is not a primitive divisor of $\mathcal{L}_t(\alpha, \beta)$. In this case, by Theorem \ref{thmBHV}, we have  $t\leq 29$.
 
 Recall that $(-dv^2,u^2)$, that is, $(-dv^2, 1)$ are the parameters corresponding to $\mathcal{L}_t(\alpha, \beta)$. Therefore Lemma \ref{lemVO} guarantees that
$ t\leq 5$. The process is similar as in the first case.

We now consider $t=5$. In this case, 
by Lemmas \ref{lemBH} and \ref{lemHO}, we have the following possibilities:
\begin{equation}\label{eqllx1}
(-dv^2, 1)=(F_{{k'}-2\varepsilon}, -L_{{k'}+\varepsilon}),
\end{equation}
\begin{equation}\label{eqllx2}
(-dv^2, 1)=(-L_{k'+\varepsilon}, F_{k'-2\varepsilon}),
\end{equation}
\begin{equation}\label{eqllx3}
(-dv^2, 1)=(L_{k'-2\varepsilon}, -5F_{k'+\varepsilon}),
\end{equation}
\begin{equation}\label{eqllx4}
(-dv^2, 1)=(-5F_{k'+\varepsilon}, L_{k'-2\varepsilon}, ),
\end{equation}
Clearly, \eqref{eqllx1} and \eqref{eqllx3} are not possible. Further \eqref{eqllx2} gives us $F_{k'-2\varepsilon}=1$ and $L_{k'+\varepsilon}=dv^2$. The first one gives us $(k', \varepsilon)\in\{(3, 1),  (4, 1)\}$, and accordingly $L_{k'+\varepsilon}=dv^2$ gives us $(d, v)\in \{(7, 1), (11, 1)\}$.  As both $d$'s  are odd, the only possibilities are $(d, v)\in \{(7, 1), (11, 1)\}$. Using these values in \eqref{eq1.4}, we get
$(d, v, u, k, n_1)\in \{(7, 1, 1, 2,1), (11, 1, 1, 3,1)\}$. Since $k$ is odd, the only possibility is $(d, v, u, k, n_1)=(11, 1,1,  3,1)$, and hence \eqref{eq1.1} gives us
$$\ell^{2m}+11a^2=4\times 3^5. $$
By \texttt{Magma}\cite{BCP1997}, we obtain
$(\ell, m, a)=(3, 2,9), (9,1,9), (24,1, 6), (31, 1, 1)$. Since $\ell$ is prime and $\gcd(k, \ell)=1$, the only possibility is $(\ell, m, a)=(31, 1, 1)$. Thus we have $(\ell, k, m, n)=(31, 3, 1, 5)$, which gives us $\gcd\left(5,\, 31-\left(\frac{-11}{31}\right)\right)=5$. This contradicts our assumption. 

Moreover, \eqref{eqllx4} gives us $L_{k'-2\varepsilon}=1$ and $5F_{k'+\varepsilon}=dv^2$. The first one gives us $(k', \varepsilon)=(3, 1)$, and thus $5F_{k'+\varepsilon}=dv^2$ gives us $(d, v)=(15, 1)$. Using  \eqref{eq1.4}, we get
$(d, v, u, k, n_1)=(15, 1,1,2,2)$, which is not possible as $n=n_1t$ is odd.  We thus arrive at $t\leq 3$.

We now consider $t=3$. Since $u=1$, comparing the real parts in \eqref{eq1.2}, we obtain  
$ 1-3dv^2=\pm4\ell^{m}$.  Clearly `$+$ve' sign is not possible, and thus we have 
 	\begin{equation}\label{eq3.6}
 		1+4\ell^m=3dv^{2}.
 	\end{equation}
Further \eqref{eq1.4} becomes
 \begin{equation}\label{eq3.7}
 		1-4k^{n/3}=-dv^2.
 	\end{equation}
Adding \eqref{eq3.6} with $3$ times of \eqref{eq3.7}, we obtain
 	\begin{equation}\label{eq3.7}
 		1+\ell^m=3k^{n/3}
 	\end{equation}
If  either $m=0$ or $m$ is even or $m$ is odd with $\ell\equiv 1\pmod 4$, then reading \eqref{eq3.7} modulo $4$, we get $2\equiv k^{n/3}\pmod{4}$, which is not possible  as $k$ is odd. Further if $m$ is odd with $ \ell \equiv 3 \pmod 4$, then  reading \eqref{eq3.7} modulo $4$, we get  $3k^{n/3}\equiv 0\pmod{4}$, which is not possible as  $k$ is odd. 
This contradicts for our assumption, and thus $t=1$. 

We now consider the final case, that is,  $\ell$ is a primitive divisor of $\mathcal{L}_t(\alpha,\beta)$. Recall that $u=1,  n=n_1t $ and $1+dv^2=4k^{n_1}$. 
Consequently, Lehmer pair becomes
$$
\alpha=\frac{1+v\sqrt{-d}}{2}, \text{ and } \beta=\frac{-1+v\sqrt{-d}}{2}.
$$
In particular,
$$
\alpha-\beta=1,\qquad
\alpha+\beta=v\sqrt{-d},
\qquad
\alpha\beta=-k^{n_1}.
$$
It follows that
$$
(\alpha^2-\beta^2)^2
=(\alpha-\beta)^2(\alpha+\beta)^2
=-dv^2.
$$
Moreover by \eqref{eq1.6}, we have
$$
L_t(\alpha,\beta)=\pm\ell^m.
$$
We now verify the hypotheses of Lemma~\ref{lem:apparition}  for the prime $p=\ell$. As 
$\gcd(k,\ell)=1$, by \eqref{eq1.1}, we have  $\ell\nmid d$.

 We next claim that $\ell\nmid v$. Assume that $\ell\mid v$. Let $\mathfrak p$ be a prime ideal lying above $\ell$. Since $\ell$ is odd,
we have,
$$
\alpha\equiv\frac12 \pmod{\mathfrak{p}} \text{ and } \beta\equiv-\frac12 \pmod{ \mathfrak{p}}.
$$
As $t$ is odd and $\alpha-\beta=1$, we obtain
$$
L_t(\alpha,\beta)
=\frac{\alpha^t-\beta^t}{\alpha-\beta}
\equiv 2^{1-t}\not\equiv0\pmod{\mathfrak p},
$$
which contradicts $\ell\mid L_t(\alpha,\beta)$. Hence our claim is proved. Furthermore, $
\ell\nmid\alpha\beta
$,
since $\alpha\beta=-k^{n_1}$ and
$\gcd(k,\ell)=1$. Therefore, 
$$
\ell\nmid 2(\alpha+\beta)^2\alpha\beta.
$$

Since $\ell$ is a primitive prime divisor of the Lehmer number $\mathcal{L}_t(\alpha,\beta)$, $\ell$ does not divide $\mathcal{L}_j(\alpha,\beta)$ for any $1\leq j<t$.
Consequently, the rank of apparition of $\ell$ in the associated Lehmer sequence is precisely $t$, and thus by Lemma~\ref{lem:apparition}, we obtain
$$
t\mid
\ell-\left(
\frac{(\alpha^2-\beta^2)^2}{\ell}
\right).
$$
Since
$$
(\alpha^2-\beta^2)^2=-dv^2
$$
and $\ell\nmid v$, we have
$$
\left(\frac{(\alpha^2-\beta^2)^2}{\ell}\right)
=
\left(\frac{-dv^2}{\ell}\right)
=
\left(\frac{-d}{\ell}\right).
$$
Therefore,
$$
t\mid
\ell-\left(\frac{-d}{\ell}\right).
$$
As $n=n_1t$, we can conclude that
$$
	t\mid
	\gcd\left(n,\,
	\ell-\left(\frac{-d}{\ell}\right)\right).
$$
However, 
$$
\gcd\left(n,\,
\ell-\left(\frac{-d}{\ell}\right)\right)=1,
$$
and thus $t=1$. Therefore by  \eqref{eq1.3} and Lemma \ref{lem}, we complete the proof.

%
 
\section{Concluding remarks }\label{S5}        
Iizuka \cite{IZ18} proved that the existence of infinitely many pairs of imaginary quadratic fields for the form $\mathbb{Q}(\sqrt{d})$ and $\mathbb{Q}(\sqrt{d+1})$ with $d \in \mathbb{Z}$, whose class numbers are divisible by $3$. Krishnamoorthy and Pasupulati \cite{KS21} extended the above result by proving the existence of such pairs of fields with class numbers divisible by a given prime $p\geq 3$. Further, Chattopadhyay and Muthukrishnan \cite{CM21} extended the above result of Iizuka to triples of imaginary quadratic fields with class numbers divisible by $3$. Recently, Hoque \cite{HO22} improved the above results by constructing an infinite family of quadruples of imaginary quadratic fields of the form $\left(\mathbb{Q}(\sqrt{d}), \mathbb{Q}(\sqrt{d+1}), \mathbb{Q}(\sqrt{d+4}), \mathbb{Q}(\sqrt{d+4p^2})\right)$with $d\in\mathbb{Z}$ and $p$ a prime, whose class numbers are all divisible by a given odd integer $n\geq 3$. This result was further extended by Chakraborty and Hoque \cite{CH23} by constructing an infinite family of certain tuples of imaginary quadratic fields of the form,
$$
\left(\mathbb{Q}(\sqrt{d}), \mathbb{Q}(\sqrt{d+1}), \mathbb{Q}(\sqrt{4d+1}),  \mathbb{Q}(\sqrt{2d+4}), \mathbb{Q}(\sqrt{2d+16}), \cdots, \mathbb{Q}(\sqrt{2d+4^m})  \right)$$
with $d\in\mathbb{Z}$ and $1\leq 4^m\leq 2|d|$, whose class numbers are all divisible by a given odd integer $n\geq 3$.  

Here, we apply Theorem \ref{thm1} and Remark \ref{rm1}(ii) to construct the following infinite family of some tuples of imaginary quadratic fields, 
$$\left(\mathbb{Q}(\sqrt{D}), \mathbb{Q}(\sqrt{D+1}), \mathbb{Q}(\sqrt{D+2^{2m}}), \mathbb{Q}(\sqrt{D+3^{2m}}), \mathbb{Q}(\sqrt{D+5^{2m}}), \ldots, \mathbb{Q}(\sqrt{D+\ell^{2m}})\right)$$ 
with $3\leq \ell< |D|^{1/2m}$, whose class groups have a subgroup isomorphic to $\mathbb{Z}/n\mathbb{Z}$. 
In particular, we prove: 
 
\begin{thm}\label{thm3} Assume that $k, \ell, m$ and $n$ as in Theorem \ref{thm1}. If $D=4(\ell^{2m}-4k^n)^n$, then the class groups of all the imaginary quadratic fields in the following tuples, 
$$\left(\mathbb{Q}(\sqrt{D}), \mathbb{Q}(\sqrt{D+1}), \mathbb{Q}(\sqrt{D+3^{2m}}), \mathbb{Q}(\sqrt{D+5^{2m}}), \ldots, \mathbb{Q}(\sqrt{D+p^{2m}})\right)$$ 
with $3\leq p< |D|^{1/2m}$ and $(D,p)=1$, have a subgroup isomorphic to $\mathbb{Z}/n\mathbb{Z}$. 
\end{thm} 

 \subsection*{Proof of Theorem \ref{thm3}}
Assume that $a=4k^n-\ell^{2m}$, where $k, m, n, \ell$ are as defined in the statement. We define the negative integer $D:=4(-a)^n$, then $D=4(\ell^{2m}-4k^n)$ and thus $\mathbb{Q}(\sqrt{D})=\mathbb{Q}(\sqrt{\ell^{2m}-4k^n})$. Therefore, by Theorem \ref{thm1}, the class group of the field $\mathbb{Q}(\sqrt{D})$ has a subgroup isomorphic to $\mathbb{Z}/n\mathbb{Z}$.

Now $D+1=4(-a)^n+1=1-4a^n$ as $n$ is odd. By (a) of Theorem \ref{thm1}, the class group of the field $\mathbb{Q}(\sqrt{D+1})$ has a subgroup isomorphic to $\mathbb{Z}/n\mathbb{Z}$.

We now consider $p$ runs over the set of all odd prime numbers. Then for some integer $m\geq 1$, $D+p^{2m}=4(-a)^n+p^{2m}$ for some integer $m\geq 1$, which can be written as $D+p^{2m}=p^{2m}-4a^n$ since $n$ is odd. Since $a$ is odd, so that by Theorem \ref{thm1}, the class group of the field $\mathbb{Q}(\sqrt{D+p^{2m}})$ has a subgroup isomorphic to $\mathbb{Z}/n\mathbb{Z}$.

\section*{Declarations}

\subsection*{Acknowledgements}
The authors are grateful to Professor Kalyan Chakraborty for his valuable suggestions which have improved the presentation of the paper. 

  \subsection*{Data Availability} This manuscript has no associated data.
 \subsection*{Conflict of interest} The author declare no conflict of interest in this paper.
\subsection*{Author's Contribution} Both the authors equally contributed to this paper.
\subsection*{Research funding} This work is  supported by ANRF Core Research Grant (CRG/2023/007323), Govt. of India, and CSIR, Govt. of India.

\end{document}